\documentclass[a4paper,11pt]{article}
\usepackage{amsmath,amssymb,xspace}
\usepackage{mathtools}
\def \RT {{\cal RT}}
\def \TRT {{\cal TRT}}

\def \cH {{\mathcal{H}}}
\def \nni {{\mathsf{nni}}}
\def \stage{{\sf Stage\,}}

\def \counter{{\sf Counter}\xspace}
\def \queue#1{{\sf Queue {#1}}}
\def \statetape{{\sf Tape S}\xspace}
\def \tape#1{{\sf Tape {#1}}}

\def \Cay {\Gamma}
\def \cCay {\widehat{\Gamma}} 
\def \Long#1{{h^c_{#1}}} 
\def \Sep {\sigma}
\def \sp {\rm{sp}}
\newcommand\emptyword{\varepsilon}    
\newenvironment{mylist}{\begin{list}{}{
\setlength{\parskip}{0mm}
\setlength{\topsep}{0mm}
\setlength{\parsep}{0mm}
\setlength{\itemsep}{0.5mm}
\setlength{\labelwidth}{5mm}
\setlength{\labelsep}{1mm}
\setlength{\itemindent}{0mm}
\setlength{\leftmargin}{6mm}
\setlength{\listparindent}{6mm}
}}{\end{list}}
\newtheorem{theorem}{Theorem}[section]
\newtheorem{proposition}[theorem]{Proposition}
\newtheorem{lemma}[theorem]{Lemma}

\newenvironment{proof}{\normalsize {\sc Proof}:}{{\hfill $\Box$}}
\usepackage{latexsym}
\title{Solving the word problem in real time in relatively hyperbolic groups}
\author{Derek F.\ Holt and Sarah Rees\\
Mathematics Institute, University of Warwick,\\
Coventry CV4 7AL, UK. D.F.Holt@warwick.ac.uk\\
Department of Mathematics, University of Newcastle,\\
Newcastle NE1 7RU, UK.  Sarah.Rees@ncl.ac.uk}
\begin{document}
\maketitle
\begin{abstract} We prove that a group that is hyperbolic relative to a
collection of subgroups, each of which has tidy real-time word problem,
has tidy real-time word problem.
\end{abstract}
\section{Introduction}
\label{sec:intro}
Let $G$ be a group with finite generating set $A$, which we assume to be closed
under inversion.  The \emph{word problem} for $G$ with respect to $A$
is defined to be the set
of words over $A$ that evaluate to the identity element of the group.
It has been known since the 1950s that there are groups in which the word
problem is not solvable (i.e.\ not a recursive set), and since that time
a number of intriguing connections between the algebraic properties of the
group and the formal language class of its word problem have been established.
The seminal result in this area, due to Muller and Shupp~\cite{MullerSchupp83},
is that  the word problem of a group is a context-free language if and only
if the group has a free subgroup of finite index.

A formal language is defined to be \emph{real-time} if an input
word can be read and processed at constant speed, and its membership in the
language determined immediately after reading the word. So this is a stronger
condition than recognising membership in linear time.
In earlier papers~\cite{Holt, HoltRees}, the authors investigated the problem
of which classes of groups have real-time word problem. This is the case,
in particular, for the important and much-studied class of
\emph{(word-)hyperbolic} groups that were introduced originally by
Gromov in~\cite{Gromov87}.

The class of hyperbolic groups has been generalised by a number of authors,
with varying definitions, to groups that are hyperbolic relative to a
collection of subgroups. The current generally agreed definition is due to
Osin~\cite{Osin}, who proved that his definition is equivalent to the
definition given by Farb~\cite{Farb} combined with the \emph{bounded coset
penetration property}, which was also introduced in~\cite{Farb} (see below
for details).

In our previous paper~\cite{HoltRees}, we studied closure properties of groups
with real-time word problem. Our work was facilitated by proving these
properties, including closure under direct and free products, for a slightly
stricter class of languages, which we called \emph{tidy}  real-time languages. 
In this paper, we prove the following closure result, which generalises and
strengthens several of the results proved in~\cite{HoltRees}.
This work was partly motivated by attempts to add detail to some of
the less formal arguments in~\cite{Farb} about the complexity of the word
problem in relatively hyperbolic groups, and we are grateful to Stefanie
Szbinden and Saul Schleimer for helpful discussions on this topic. 

\begin{theorem}\label{thm:main}
Let $G$ be a finitely generated group that is hyperbolic relative to a
collection $\cH$ of subgroups, and suppose that each group in $\cH$ has tidy
real-time word problem. Then $G$ has tidy real-time word problem.
\end{theorem}

Let $G$ be a group with finite generating set $A$.
Using a definition which by \cite[Theorem 6.10]{Osin} is equivalent to
that of Osin \cite[Definition 2.35]{Osin} for finitely generated groups,
we define $G$ to be {\em hyperbolic relative to}
a collection of subgroups $\cH$ if the following two conditions hold,
where $H^\# \coloneqq H \setminus \{1\}$ for each $H \in \cH$, and
$\widehat{A}$ denotes the union of $A$ with a set of symbols in correspondence
with $\bigcup_{H \in \cH}H^\#$.
\begin{enumerate}
\item[(1)] 
The Cayley graph $\cCay:= \cCay(G,\widehat{A})$ is $\delta$-hyperbolic for some
$\delta$; and
\item[(2)] $G$ satisfies the `bounded coset penetration' condition  of
\cite{Farb}.
We explain that condition and discuss basic properties of relatively hyperbolic
groups in Section~\ref{sec:relhyp} below.
\end{enumerate}
Note that, by \cite[Corollary 2.48]{Osin}, these hypotheses imply that the
collection $\cH$ is finite.

We say that $G$ has {\em real-time word problem} over $A$
if there is an algorithm that runs on a real-time Turing machine,
as defined in Section~\ref{sec:RTTM} below,
which solves the word problem for $G$ over $A$. That is, it accepts an input
word $w$ over $A$ if and only if $w =_G 1$. 
It is straightforward to prove that both of these properties (relative
hyperbolicity and real-time word problem) are independent of the
choice of the finite generating set $A$ of $G$.

In~\cite{Holt}, the first author proved that hyperbolic groups have real-time
word problem. Then in~\cite{HoltRees} the authors introduced the (possibly) more
restricted class of groups for which the word problem can be solved on
a {\em tidy} real-time Turing machine (defined below), and established a
number of closure conditions for this class, as well as showing that
various groups with {\em Cannon algorithms}, as defined in
\cite{GoodmanShapiro}, lie in the class. These include all finitely generated
nilpotent groups (such as the Heisenberg group) and geometrically finite
hyperbolic groups (we provide a specific example of a geometrically finite hyperbolic group  at the end of
Section~\ref{sec:RTTM}).

Section~\ref{sec:RTTM} below contains the definitions of real-time and tidy
real-time Turing machines.  Section~\ref{sec:relhyp} contains a brief review of
the standard material we require on relatively hyperbolic groups. In addition,
we need a precise formulation of results about coset subword reduction
in~\cite[Section 3.4]{Farb}; we defer that formulation and the
corresponding proofs to Section~\ref{sec:relhypprops}.
We describe the reduction process that we shall use to solve the word problem
in the group $G$ in Section~\ref{sec:reduction}, and then a real-time
Turing machine that performs that process in Section~\ref{sec:theTM}. 
We prove that the Turing machine works as claimed in Section~\ref{sec:proof}.
Finally, in Section~\ref{sec:relhypprops}, we prove the required result on
coset subword reduction, together with another result that establishes
its applicability to our algorithm.

\section{Real-time Turing machines}
\label{sec:RTTM}
A {\em real-time Turing machine} is defined to be a deterministic Turing
machine with finitely many doubly-infinite tapes, which completes
the processing of its input word as it finishes reading it, and then either
accepts or rejects the input word.
One tape is reserved for the input word, which is written
from left to right with consecutive letters in consecutive positions on the
tape; the head pointing at that tape points initially at the leftmost letter
of the input, and always moves to the right after reading an input letter.
A single `move' of the machine consists of reading one symbol from the
input tape and performing a single (possibly empty) `read $+$ action' operation 
on each of the non-input tapes.
During such an operation, the read-write head on a tape 
reads the letter it is currently pointing at and, depending on that letter
and the letters it is reading on the other tapes, it may delete or write
over that letter, and then may stay put, or move to the position 
either directly to the left or directly to the right of its current position. 
A \emph{real-time algorithm} is one that runs on a real-time Turing machine.

In fact, we may modify the above definition to allow 
a real-time Turing machine to do a bounded number of operations
(bounded by a constant $K+1$)
on each of its tapes other than the input tape, for each input letter read.
For such a machine, in addition to the {\em input-reading} moves that we have
described above, in which a single symbol is taken from input and then a single
operation performed on each of the non-input tapes, we allow {\em no-input}
moves, in which no symbol is taken from input but still a single operation is
performed on each non-input tape; we require only that at most $K$ no-input
moves are allowed between two input-reading moves. 
Given such a machine, a Turing machine for which a move consists of a single 
operation on each tape can be constructed from it by increasing the 
number of tapes by a factor of $K+1$. We shall use this alternative definition
without further comment from now on.

As we shall see later, it is convenient not to allow our Turing machines to
shift between a finite number of states, but rather to operate purely with
tapes.
To achieve this, 
we shall assign one of the tapes as a {\em state tape} {\statetape},
with a single cell, which is used to record what would be the current state
if states were allowed. It will also be convenient to allow our machines to
have a fixed finite number of possible outputs (rather than just accept or not),
and we can use the contents of \statetape after reading the input word to
specify this output.

We are interested in a subclass of real-time algorithms, which
we shall call {\em tidy real-time algorithms}, and which are implemented 
on {\em tidy real-time Turing machines}.  We define such a machine to be 
a Turing machine as above, but with a finite number of semi-infinite (rather
than doubly-infinite) tapes, whose heads remain always at the rightmost end of
the contents of the tapes (so that the tapes are basically stacks), and which
halts with all of its tapes other than the input tape empty whenever it accepts
an input word. 

It is well known that any Turing machine is equivalent to a machine with 
two stacks; a machine with $2n$ stacks is constructed from one with $n$
tapes  by splitting each tape into two portions at the tape-head.
So the only restriction we have added above is that the tapes/stacks
are assumed to be empty whenever an input word is accepted.
It is not clear to us how much of a restriction this is.
We note that all of the examples we know of groups with real-time
word problem actually have word problem in tidy real-time. Further,
we proved in \cite[Proposition 3.2]{HoltRees} that the family of tidy
real-time groups is closed under free products, but we could not prove that
the same is true of real-time groups. Similarly, we do not know whether
the main result of this paper remains valid without the tidiness hypothesis.

We define $\RT$ to be the family of groups with real-time word problem,
and $\TRT$ to be the family of groups with tidy real-time word problem. 
Note that both the fact that geometrically finite hyperbolic
groups lie in the class $\TRT$ (\cite[Theorem 6.1]{HoltRees}) and the closure
of $\TRT$ under free products are special cases of the main result
(Theorem~\ref{thm:main}) of this current paper.
A  group is defined to be \emph{geometrically finite hyperbolic} if it is
the fundamental group of a geometrically finite hyperbolic manifold.
For example, the fundamental group of the complement of the
figure-eight knot with presentation
$\langle a,b \mid ab^3a = ba^2b  \rangle$ is geometrically finite hyperbolic; it is also
hyperbolic relative to the free abelian subgroup
$\langle ab, aba^{-1}bab^{-1}a^{-1}b \rangle$.

\section{Relatively hyperbolic groups}
\label{sec:relhyp}
Let $G$ with finite generating set $A$ be hyperbolic relative to a
collection $\cH$ of parabolic subgroups.
We may assume that $A$ is closed under inversion, and does not contain a
representative of the identity, and we make these assumptions about all
generating sets in this article.
We recall from the introduction our definitions of
$H^\#$ as $H \setminus\{1\}$ and of $\widehat{A}$ as the union of $A$ with
a set of symbols in correspondence with $\bigcup_{H \in \cH} H^\#$.
We define a word over $A$ or $\widehat{A}$ to be a string of symbols from $A$
or $\widehat{A}$.
The length of a word $w$, written $|w|$, is its length as a string.
We denote by $\overline{w}$ the group element represented by the word $w$.
We define $\Cay$ to be the Cayley graph of $G$ over $A$, and $\cCay$ to be the
Cayley graph of $G$ over $\widehat{A}$;
both graphs have vertex set $G$, but the edges
of $\Cay$ form a proper subset of those of $\cCay$.
For $g \in G$, 
we define $|g|_\Cay$ to be the length of a shortest path in $\Cay$ 
from the identity vertex to the vertex $g$, and $|g|_{\cCay}$ to
be the length of the shortest path in $\cCay$ from the identity vertex to the
vertex $g$; those shortest paths are labelled by the shortest words $w$ over $A$
or $\hat{A}$ (respectively) with $\overline{w}=g$, and  we may also call those
lengths the $\Cay$-geodesic or
$\cCay$-geodesic lengths of $g$, respectively. 

By \cite[Corollary 2.48]{Osin}, the set $\cH$ of parabolic subgroups is
finite.
By \cite[Propositions 2.29 and 2.36]{Osin}, the subgroups $H \in \cH$ are
finitely generated, and the intersection of any two of them is finite.
For a finite generating set $A$ of $G$ and each parabolic subgroup $H$, we
define $A_H$ and $\widehat{A}_H$ to consist of those
symbols in  $A$ and $\widehat{A}$ that represent elements of $H$
(so, essentially, $ A_H \coloneqq A \cap H^\#$ and
$\widehat{A}_H  \coloneqq \widehat{A} \cap H^{\#}$, and we will think of those
sets both as sets of symbols and as subsets of $H$).
It is convenient to assume that the generating set $A$ of $G$ contains all
elements in the finite intersections of parabolics, and that
$H = \langle A_H \rangle$ for each parabolic subgroup $H$.
By \cite[Corollary 5.4\,(a)]{AC}, we may assume also that each element
$h \in H$ is represented by a word over $A_H$ that is geodesic for $h$
as a word over $A$.  We call elements of $\widehat{A}$ that lie in
$\widehat{A}_H$ for some $H \in \cH$ \emph{parabolic} letters.

A {\em component} of a word $w$ over $A$ is
a maximal subword in which all letters lie in the same parabolic subgroup.
We define the \emph{derived word} $\widehat{w}$ to be the word derived from $w$
by replacing each component by the appropriate element of $\widehat{A}$.
(As in \cite{AC}, to resolve ambiguities in the presence of finite
intersections of parabolic subgroups, we define $\widehat{w}$ such that
if $x,y$ are consecutive letters in $\widehat{w}$ with $x\in A_H$ for some
parabolic subgroup $H$, then $y \not\in A_H$.)

Recall from \cite{Osin,Farb} that a word $w$ over $A$ (or its derived word
$\widehat{w}$) is said to {\em penetrate} a coset $gH$ if $w$ has a prefix $vx$
with $x \in A_H$, for $v$ a word over $A$ that evaluates to the element $g$
of $G$.  (Note that our assumption on $A$ implies that $x \ne_G 1$.)
We say that $w$ and $\widehat{w}$ are 
{\em without backtracking} if, for every
coset $gH$ that $w$ penetrates, $w$ never re-enters $gH$ after leaving it.

The algorithm that we shall define in Section~\ref{sec:reduction}  uses a constant $c$.
We set $c$ to be the constant that is called $c(3)$ in Farb's definition of the {\em bounded penetration
property} (BCPP) in \cite[Section 3.3]{Farb}. It now follows from the BCPP
that, if $u$ and $v$ are words over $A$ such that $\widehat{u}$ and
$\widehat{v}$ are $(3,0)$-quasigeodesic words without backtracking,
and $d_{\Cay}(\overline{u},\overline{v}) \le 1$, then
the following hold:
\begin{enumerate}
\item If $u$ penetrates a coset $gH$ but $v$ does not penetrate $gH$, then
$u$ travels a $\Cay$-distance at most $c$ in $gH$.
\item If $u$ and $v$ both penetrate the same coset $gH$, then the vertices
of $\Cay$ at which $u$ and $v$ enter $gH$ lie a $\Cay$-distance at
most $c$ from each other, and similarly for the vertices of $\Cay$ at which
$u$ and $v$ exit $gH$.
\end{enumerate} 
When words $u$ and $v$ both penetrate the coset $gH$, we call the corresponding
$H$-components of $u$ and $v$ {\em connected} components.

We suppose that every geodesic triangle in $\cCay$ is
$\delta$-thin with $\delta$ a positive integer,
as defined in \cite[Definition 1.5]{AL}, and define  $k := 4\delta \ge 4$.

\section{The reduction process}
\label{sec:reduction}

We solve the word problem in $G$ as follows.
Given an input word $w$ over the generating set $A$ of $G$, we decide whether
$w =_G 1$ by attempting to replace $w$ by a shorter word representing the
same group element, as explained below.  The output `$w=_G 1$' will be
returned (that is, the input word will be accepted by the real-time Turing
machine that implements the algorithm) when the reduction is to the empty word,
and `$w\neq_G 1$' will be returned in various other situations,
as we shall see below.

We would like to start the reduction process by first rewriting $w$ to its
derived word $\widehat{w}$, over $\widehat{A}$ and then applying length
reducing rules (essentially a Dehn algorithm) to reduce $\widehat{w}$ to a
word that traces out a $k$-local geodesic in the Cayley graph $\cCay$ for $G$,
where $k$ is as defined at the end of Section~\ref{sec:relhyp}.
We would need to perform those two processes simultaneously, as we read $w$
from left to right, in order to perform the algorithm in real-time.

However, since $\widehat{A}$ is (in general) infinite, rather than rewrite $w$
to $\widehat{w}$, we rewrite it to a related word over a finite alphabet
$\widehat{A}_c \cup (\bigcup_{H \in \cH}\Long{H})$.  The set $\widehat{A}_c$
is defined to be the union of $A$ with the subset of $\widehat{A}$ that
consists of those elements of the parabolic subgroups that have $\Cay$-length
at most $c$, where $c$ is the constant defined in Section~\ref{sec:relhyp};
we also define
$\widehat{A}_{c,H} \coloneqq \widehat{A}_c \cap H^{\#}$ for each $H \in \cH$.
For each $H \in \cH$, 
the letter $\Long{H}$ represents an unspecified element
of $H$ with $\Cay$-length greater than $c$ (note that we use the same letter
for each such element in $H$), as will be explained below.
The symbol $\Long{H}$ can be regarded as a placeholder, where the specific
element of $H$ that it represents is encoded in the contents of the $N$
parabolic tapes that are processing it (these tapes are described below).

We need to rewrite and reduce at the same time, and we do this by using
reduction rules of five types.  All of the rules are pairs of words $(v,u)$
over $\widehat{A}_c \cup \bigcup_{H \in \cH} \{ \Long{H} \}$ with
$v=_G u$, $|v|\leq k$ and  either $|v|>|u|$ or $|\widehat{v}| > | \widehat{u}|$.
The five types are as follows.
We shall specify 
in the paragraph following the list 
which pairs are `eligible' in the rules of types 2--5.
\begin{enumerate}
\item All $(v,u)$ with $v=h_1h_2$ , $u=h_3$ or $\emptyword$, 
$h_1,h_2,h_3 \in \widehat{A}_{c,H}$, and $v=_G u$.

\item 
All eligible pairs $(v,u)$ over $\widehat{A}_c$ with $v=_G u$ and
$|u| < |v| \le k$.

\item For each parabolic subgroup $H$ and each letter 
$h \in \widehat{A}_{c,H} \cup \{\Long{H}\}$, all eligible pairs $(h v',  h u')$
with $v' =_G u'$, such that $u'$ and $v'$ are words over
$\widehat{A}_c$ with $|v'| = |u'| < k$, and the word $v'$ does not
begin with a letter from $H$, but $u'$ begins with a letter from $H$.

\item For each parabolic subgroup $H'$ and each letter
$h' \in \widehat{A}_{c,H'}$, all eligible pairs $(v'h', u'h')$ with $v'=_G u'$,
such that $u'$ and $v'$ are words over $\widehat{A}_c$ with $|v'| = |u'| < k$,
and the word $v'$ does not end with a letter from $H'$,
but $u'$ ends with a letter from $H'$.

\item For all parabolic subgroups $H$ and $H'$, for each letter
$h \in \widehat{A}_{c,H} \cup \{\Long{H}\}$, and each letter
$h' \in \widehat{A}_{c,H'}$, all eligible pairs $(hv'h', hu'h')$ with
$v'=_G u'$, such that $u'$ and $v'$ are words over $\widehat{A}_c$
with  $|u'| = |v'|+1 < k$, and the word $v'$ does not begin with a
letter from $H$ or end with a letter from $H'$, but $u'$ begins with a
letter from $H$ and ends with a letter from $H'$. 
\end{enumerate}

Since $v$ and $u$ have bounded lengths in all five types of rules, the
total number of such rules is bounded.
In the rules of type 2, we assume that, for all $H \in \cH$, the
words $v$ and $u$ contain no subwords of the form $h_1h_2$ with
$h_1,h_2 \in \widehat{A}_{c,H}$, and we make the same assumption for the words
$v'$ and $u'$ in the rules of types 3--5.
We assume also that the right-hand sides of the rules are themselves reduced
with respect to these rules; that is, none of the reduction rules can be applied
to any of their subwords.  So, for example, in rules of type 3, if
$h \in \widehat{A}_{c,H}$ and the first letter of $u'$ is $h' \in H$, then we
cannot have $hh' \in \widehat{A}_{c,H}$, since in that case we could apply a
rule of type 1 to the subword $hh'$ of $u$.
The eligible pairs of rules of types 2--5 are all those that satisfy these
restrictions.

We observe that rules of type 1 are needed to perform a process similar to the
computation of the derived word for the input.  Rules of types 2--5 are needed
as part of a kind of Dehn algorithm.
Our aim is to apply Propositions~\ref{prop:klocalgeodesic}
and~\ref{prop:tape1word} below to the resulting reduced word,
in order to conclude that it defines a $k$-local geodesic in $\cCay$
representing the same group element as the input word.

But to apply these propositions, we need the word to have no two successive
letters lying in the same parabolic subgroup.  The rules of types 1--5
alone are not sufficient to achieve this: a word that is reduced with respect
to these rules could still contain arbitrarily long
subwords over some $\widehat{A}_{c,H}$, because the product in $G$ of two
elements of $\widehat{A}_{c,H}$ need not lie in $\widehat{A}_{c,H}$.
In order to transform $w$ to its
derived word $\widehat{w}$ we need to use $\TRT$ Turing machines that solve
the word problem in parabolic subgroups; these machines exist by assumption.

We choose the machines to have input alphabets $\widehat{A}_{c,H}$, and modify
them to produce tidy real-time machines that recognise all words
representing group elements in these subgroups with $\Cay$-length at most $c$
or, equivalently, group elements represented by elements of the finite set
$\widehat{A}_{c,H} \cup \{1\}$.
For a tidy real-time machine there can be only a finite number of configurations
that represent these elements, so this modification is straightforward, and
we can make use of the capability of our real-time machines to have
multiple possible outputs, and hence return the element of
$\widehat{A}_{c,H} \cup \{1 \}$ that is represented by the input word.
Given such a machine, with any word $w'$ over $\hat{A}_{c,H}$ as input, we can
either compute a single element $h$ of $\hat{A}_{c,H} \cup \{\emptyword\}$ as
output or determine that the element of $H$ represented by the word $w'$ has 
length greater than $c$ over $A$; in our reduction process, either $h$ or
$\Long{H}$ will be substituted for $w'$ in the word currently being reduced.
We define $N$ to be the maximum number of tapes required by any of these
tidy real-time machines that solve the word problem in the parabolic subgroups.

Of course, since a single reduction of a word may introduce a prefix needing 
further reduction, some backtracking will be necessary within the reduction 
process.  How this backtracking is achieved on a real-time machine is explained
in the following section, which also includes pseudocode for a procedure
{\bf LookForReduction()} that is called by the main algorithm to implement the
reductions described in this section.

\section{Description of the tidy real-time Turing machine that solves the word
problem}
\label{sec:theTM}
Our construction of the tidy real-time machine for the group $G$ that we use to
perform the reduction process described in Section~\ref{sec:reduction}
is based on the construction that proves \cite[Theorem 4.1]{HoltRees}.  However
we need $1+N$ extra work-tapes (in addition to the four of~\cite{HoltRees}),
where $N$ is as defined above.
One of these is the state tape, \statetape, used to mimic states, each of which
We mention four of these variables 
\stage, \counter, \queue{1}, and \queue{2}, to which we shall refer explicitly
in our description of the operation of the machine, but other variables 
which we shall not mention explicitly would be required in an implementation
(for controlling the removal of left-hand sides from a tape, for example).
In order to satisfy our conditions for a $\TRT$  machine,  we assume that
{\statetape}  contains just one cell that holds the current value of this
$n_s$-tuple.
The remaining $N$ work-tapes are used to work within the parabolic subgroups.

We recall the following assumption from Section~\ref{sec:reduction}.
For each parabolic subgroup $H$, there exists a $\TRT$ Turing
machine which, on input of a word over $A_{c,H}$, determines whether the
element of $H$ represented by that word lies in the finite set
$A_{c,H} \cup \{1\}$ and, if so, identifies that element.

We use the same $N$ work-tapes for each individual computation in any one of the
parabolic subgroups, and call them the \emph{parabolic tapes};
it is possible that, for computation in some subgroups $H$, fewer than $N$
work-tapes will be actively used beyond the initialisation stage. 
We initialise a computation within a subgroup by writing a separator symbol 
$\Sep$ onto the right-hand end of each of the parabolic tapes; the letter
$\Sep$ is not a tape letter of any of the $|\cH|$ machines, and
is considered to mark the left-hand end of each of the work-tapes during 
that computation.  At any time, if the parabolic tapes are non-empty,
then the computation to the right of all $\Sep$ letters within those is the
{\em active} computation.  If the active computation terminates (because
the word being processed
represents an element of $\widehat{A}_{c,H} \cup \{1 \}$), then we remove 
from the parabolic tapes 
all tape letters from the active computation together with the $\Sep$
letters now at the right-hand ends of the tapes, and the next computation to
the left (if there is one) becomes the active one. (This process explains why
it is more convenient for our real-time machines not to have states.)
As will be clear when we describe the algorithm, these real-time machines take
their input from the right-hand end of \tape{1}.

We number the other five tapes of our new Turing machine 0--4. 
\tape{0} is the input tape, containing the input word $w$, and  1--4 are 
work--tapes, which are empty at the start. {\sf Tapes} 3 and 4 use the alphabet 
$\widehat{A}_c $, and \tape{1} and \tape{2} the slightly larger set
$\widehat{A}_c \cup (\bigcup_{H \in cH} \Long{H})$;
both alphabets are defined in Section~\ref{sec:reduction}.

Tapes 1--4 are used to run the reduction algorithm on $w$, whose
rules are described in Section~\ref{sec:reduction}.
In the algorithm, the word for reduction is read letter by letter
onto \tape{1}.
By using the reduction process we describe in pseudocode in
Section~\ref{subsec:MainAlg} below,
we keep the word held on \tape{1} reduced, i.e.\ it contains no left-hand
sides of any of the five types of reduction rules as subwords.
The algorithm alternates between two stages; at stage 1, letters are
read onto \tape{1} from the input \tape{0}, but at stage 2 (which is entered 
when a rule is applied and backtracking is necessary), letters are read onto
\tape{1} from \tape{2}. The variable \stage (initially set to be 1) records
which of the two stages the algorithm is in.

We shall prove in Proposition~\ref{prop:tape1word} below that, when the
algorithm terminates, the word on \tape{1}
satisfies the hypotheses of Proposition~\ref{prop:klocalgeodesic},
irrespective of the actual group elements in $H$ represented by the letters
$\Long{H}$ that it contains, and so (by application of Proposition~\ref{prop:klocalgeodesic}) it is a $k$-local geodesic in $\cCay$.

To enable our real-time Turing machine to recognise the left-hand side of a
reduction rule at the right-hand end of \tape{1}, we assume that at all times
\tape{1} `knows' its rightmost $k$ letters. This can be achieved for example by
extending the tape alphabet of \tape{1} so that each letter represents a
sequence of $k$ letters of the original alphabet.
The machine also `knows' the left- and right-hand sides of each of the
boundedly many reduction rules of the five types described above, in the
sense that its transition rules allow it to recognise the left-hand side of a
rule, and then write the corresponding right-hand side to a tape.

\tape{2} is used to store the reductions of strings that are taken off
\tape{1} when backtracking is necessary.
\tape{3} and \tape{4} are used for queueing unprocessed input while letters on
\tape{2} are being processed. 
We need two such queues because we need to be able to continue to
read and queue from the input tape while previously queued input is being
transferred onto \tape{2} for processing; we call the two queues \queue{1} and \queue{2},
and always one is \tape{3} and one is \tape{4}, but they swap repeatedly.
\queue{1} is the queue onto which letters are read directly from input
\tape{0}, and \queue{2} is the queue from which letters are read onto \tape{2}.
Initially \queue{1} is set to be \tape{3} and \queue{2} is set to be \tape{4},
but when \tape{2} becomes empty, \queue{1} is reset to be the tape that
was previously \queue{2} (which is now empty), and \queue{2} is set
to be the tape that was previously \queue{1}.

The algorithm involves a constant $K$, which is an even integer, where $K/2$ is
chosen to be larger than the constant $C'$ that we shall meet later, which
is defined to be one more than the maximum number of tape moves required to
carry out a reduction resulting from an application of a single reduction rule.
That is, $C'$ is one more than the maximum number of non-input moves that could
be made in a single call to the procedure 
{\bf LookForReduction()} defined in Section~\ref{subsec:LFR}.
(The precise requirement for $K$ is determined at the end of the correctness
proof in Section~\ref{sec:proof} below.)
The constant $K$ is used as an upper bound on the number of moves on the
$5+N$ non-input tapes (Tapes 1--4, \statetape, and the $N$ parabolic tapes)
between two letters being read from the input \tape{0};
at some times input is read more frequently, and sometimes at a specified rate.
In fact, in various cases arising in the algorithm, we specify that a letter
is read from \tape{0} as soon as at least $K/2$ (not $K$) moves have been made
on non-input tapes;
this is because, before the algorithm reached that case, up to $K/2$ moves could
already have been made on those since the last input letter from \tape{0}.
And in fact at the first point where at least $K/2$ moves have been made,
there have been at most $K/2+C'$  (where $C' < K/2$ is defined above).
Hence it is guaranteed that there have been at most $K$ moves between letters
being read from input.

We use a variable \counter at stage 2, to record the number of
no-input moves performed by the machine since
either the last input-reading move or the machine entered the current phase
(whichever event is more recent).  
We need \counter in order to determine when to read an input letter from
\tape{0}; during stage 2, we need to read more frequently from \tape{2} and
from \queue{1} than from \tape{0}, but this does not happen in stage 1.

We describe the algorithm on input word $w$ in pseudocode 
in Section~\ref{subsec:MainAlg}.  The main
algorithm calls a procedure {\bf LookForReduction()},
described in pseudocode in Section~\ref{subsec:LFR}.
At some places in the pseudocode  we have put comments, within double
parentheses `((' and `))', to aid understanding.

\subsection{Main algorithm}
\label{subsec:MainAlg}
We recall that the tidy real-time machine that we are describing for solving the
word problem in the group $G$ accepts a word if and only if $w =_G 1$. We see
from the following pseudocode that the tapes are all empty when a word is
accepted, so the machine is tidy.
If the word is not accepted, then the tapes will typically not be empty, but
this does not affect the tidiness of the machine. (In fact, when the
computation halts without accepting the input word $w$, the $N$ parabolic tapes
will often still contain encodings of long parabolic subwords arising from
the reduction of $w$.)
\begin{description}
\item[Initialisation:] Set read head at left-hand end of \tape{0}.\\
Initialise (\stage,\counter,\queue{1},\queue{2}) as (1,0,\tape{3},\tape{4}).
\item[Stage 1:]
((At this point we always have
 (\stage,\counter) equal to (1,0), and both queues empty, and 
none of \counter, \queue{1}, \queue{2} can change during Stage 1.))
\begin{description}
    \item[while] \stage=1 and there is an input letter $x$ to read on \tape{0}:
\vspace*{-10pt}
	\begin{mylist}
          \item {\bf read} $x$, move right on \tape{0},
	      write $x$ at right-hand end of \tape{1};
          \item {\bf LookForReduction()}; 
	  \item ((\stage may be reset during procedure.))
          \item {\bf if} \stage=2 {\bf then}:
               {\bf break} and {\bf enter} Stage 2;
          \item {\bf else} {\bf continue}; ((to top of while loop)) 
        \end{mylist}
    \item \hspace*{-15pt}
    ((We reach this point if we exit the Stage 1 while loop 
		without being directed to Stage 2.))
    \item[return] $w=_G 1$ if \tape{1} is empty, and $w \neq_G 1$ otherwise.
\end{description}
\item[Stage 2:] 
\begin{description}
    \item[while] \counter $< K/2$ or there is input to read on \tape{0}: 

	\begin{description}
	\item[if] \counter $\ge K/2$, {\bf then}: read $x$ from \tape{0} onto
	the right-hand end of \queue{1}, 
	move right on \tape{0}, reset \counter to 0;
	\item[if (A)] there is no letter to read from \tape{2},
           but there are still letters on \queue{1}, {\bf then}:
           \begin{description}
	     \item ((We are entering a new phase. Currently \counter $ < K/2$.))
	     \item reset \counter to 0, swap \queue{1} and \queue{2};
	      \item ((Next we move the reverse of  \queue{2} to \tape{2}.))
	      \item {\bf while} \queue{2} is non-empty:
	        \begin{description}
		   \item read and delete the rightmost letter from \queue{2},
		        write it at the right-hand end of \tape{2}, increment
		        \counter.
		    \item {\bf if} \counter $= K/2$, {\bf then}:
		        \begin{mylist}
		            \item {\bf if} there is still input $x$ to read on
                              \tape{0}, {\bf then}:\\
     		                write $x$ at the right-hand end of \queue{1}, 
			        move right on \tape{0}, and reset \counter to 0;
     		             \item {\bf else} {\bf return} $w \neq_G 1$;
		         \end{mylist}
		     \end{description}
	    \end{description}
	    \item[elif (B)] there is no letter to read from \tape{2} and there
               are no items on \queue{1}, {\bf then}: \\
(( both queues are now empty ))\\
reset \counter to 0 and \stage to 1, {\bf break} and
               {\bf go back} to 
               Stage 1;
	 \item[(**)] 
	 ((At this point,  \tape{2} is non-empty and \counter$ < K/2$.))
	 \item[read and delete] the rightmost letter on \tape{2} and write it
	 at the right-hand end of \tape{1}; 

	\hspace*{-21pt}$\counter \coloneqq \counter+1$;

         \item[LookForReduction()]\hspace*{-5pt};

         \item[continue]\hspace*{-5pt}; ((to top of while loop))
	\end{description}
	\item \hspace*{-15pt}
	((We reach this point if we exit the Stage 2 while loop
	  without being redirected to Stage 1.))
	\item[return] $w \neq_G 1$.
\end{description}
\end{description}

\subsection{The procedure {\bf LookForReduction}()}
\label{subsec:LFR}
\begin{description}
  \item[If (a)] a left-hand side of a reduction rule is seen at
    the right-hand end of \tape{1}, {\bf then}:
    \begin{mylist}
      \item delete all of the left-hand side of the rule from \tape{1};
      \item {\bf if} the left-hand side occupied the whole of \tape{1}
        and the reduction rule is of type 1 or 2, {\bf then}:\\ 
                 write the right-hand side of the rule onto \tape{1};
      \item {\bf elif} the right-hand side of the rule is non-empty
       {\bf then}:\\
              write the reverse of the right-hand side of the
        rule at the right-hand end of \tape{2}, and set \stage to 2; 
    \end{mylist}
  \item[elif (b)] the rightmost two letters $h_1$ and $h_2$ of \tape{1}
    both lie in $\widehat{A}_{c,H}$ for some parabolic subgroup $H$
           but the element $h_1h_2$ is not in $\widehat{A}_{c,H} \cup \{1\}$,
           {\bf then}:
      \begin{mylist}
         \item
	    delete the letters $h_1$ and $h_2$ from \tape{1},
	    write the separator symbol $\Sep$ at the right-hand end
            of each of the parabolic tapes, activate on those a new
            instance of the tidy real-time machine for $H$, process on
            that machine the length 2 word $h_1h_2$, and
            write $\Long{H}$ at the right-hand end of \tape{1}; 
      \end{mylist}
  \item[elif (c)] the rightmost two letters of \tape{1} are $\Long{H}$
    and $h$ for some parabolic subgroup $H$ and
    $h \in \widehat{A}_{c,H}$, {\bf then}:
       \begin{description}
          \item  process $h$ on the currently active tidy real-time
             machine for $H$, reading and deleting it from \tape{1};
          \item {\bf if} that machine reports that the resulting
            element $h' \in H$ has $\Cay$-length $\leq c$ {\bf then}:
             \begin{mylist}
                \item (( In this case, $h'$ lies in $\widehat{A}_{c,H}$.
                         We cannot have $h'=_G1$ since
                         $|\Long{H}|_\Cay > |h|_\Cay$.))
                \item clear the contents of each of the parabolic tapes
                   from the right, up to and including the rightmost
                   separator symbol $\Sep$, and delete the letter
                   $\Long{H}$ from \tape{1}; 
                 \item {\bf if} \tape{1} is now empty, {\bf then}: write
                    $h'$ at the right-hand end of \tape{1}; 
                 \item {\bf else}: write $h'$ at the right-hand end of
	                   \tape{2}, and set \stage to 2; 
              \end{mylist}
       \end{description}
\end{description}
 Let $\nni$ be the number of no-input moves 
           within this call to this procedure; \\
 ((We have $\nni < C'$, where $C'$ was defined above.))

 {\bf if} \stage=2 {\bf then} $\counter \coloneqq \counter+\nni$;

{\bf return;}

\section{Proof of Theorem~\ref{thm:main}}
\label{sec:proof}

This proof is based on the proof of \cite[Theorem 4.1]{HoltRees}, which used a
similar construction. However we note that as we re-examined that proof we
discovered an inaccuracy in the derivation of the inequality labelled $(*)$
within it (specifically, a few lines after $(*)$ we claimed an upper bound
on $kr_i$, which is not valid:
note that the $k$ in \cite{HoltRees} corresponds to $K$ in
the current paper). So we have used a slightly different argument at the
analogous point in this current proof, and we are confident that the adjusted
argument can also be used in \cite{HoltRees}.

We prove Theorem~\ref{thm:main} by verifying that the Turing machine described
in Section~\ref{sec:theTM} is a tidy real-time machine that accepts a word
$w$ if and only if $w$ represents the identity of $G$.

We first verify that at most $K$ no-input moves are made on the work-tapes
between two input-reading moves and also, in Stage 2, at least $K/2$ such moves
are made. We see from the code that if {\bf LookForReduction()} is called
in Stage 1 and \stage remains $1$ during the call, then at most $C'$
no-input moves are made during the call where $C' < K$ (in fact $C' < K/2$).

So suppose that we are in Stage 2. As we shall see below, the execution of the
algorithm during an instance of Stage 2 will be split into a succession of
phases, where a new phase begins whenever \tape{2} is empty. We see directly
from the code that a reading move is executed only when \counter is at least
$K/2$, and \counter is always at most the number of no-input moves since the
last input-reading move. For the upper bound, note that we need to set \counter
to $0$ at the beginning of each phase to ensure that the upper bound on $r_i$
used below is correct. Before we do this, we have \counter$ <K/2$, and
then a further $K/2$ operations could occur before the next read operation,
giving a total less than $K$.
Also, at $(**)$ in the code we have \counter$ <K/2$,
and this could be followed by up to $C'$ no-input operations 
while performing a substitution. Since $C' < K/2$, we again have fewer than
$K$ operations between successive read operations.

We can see that the algorithm returns the statement $w=_G 1$ only if, while in
Stage 1, it finds no input from \tape{0}, and \tape{1} is empty.
In this case, all other tapes  are also empty.  Further, in this case $w$ has
been reduced to the empty word using rewrite rules together with Turing machines
for the parabolic subgroups, and hence $w$ must represent the identity
element of $G$.

To complete the proof we need to verify correctness when the algorithm returns
$w \neq _G 1$. This occurs  when the algorithm terminates after reaching the
end of \tape{0} either at Stage 1, or in two different places in Stage 2.

Recall that the word $w_0$ on \tape{1} may contain instances of
symbols $\Long{H}$, which represent elements $h \in \widehat{A}_H$ of
$\Cay$-length greater than $c$. We denote by $\widetilde{w_0}$ the word
over $\hat{A}$
obtained by replacing each occurrence of $\Long{H}$ by the element of
$H$ that it represents.

When the algorithm reaches the end of the input in  Stage 1,
the statement $w \neq_G 1$ is returned in a situation
where a non-empty word $w_0$ is on \tape{1}, 
and the algorithm looks for input on \tape{0} but finds none. 
In this case $\widetilde{w_0}$  is the reduction of the full input $w$,
and by Proposition~\ref{prop:tape1word} below we have
$\widetilde{w_0} \neq_G 1$.
(Note that $|w_0|>1$ is assumed in Proposition~\ref{prop:tape1word} but,
since all of the symbols on \tape{1} represent non-identity
elements of $G$, this is also true when $|w_0|=1$.)

So now suppose that the statement $w \neq_G 1$ is returned from Stage 2.
Let $w_0$ be the word on \tape{1} immediately before the letter is read from
the input \tape{0} that sparks entry into stage 2; note that this can occur
only when $|w_0|>1$.  We can apply Proposition~\ref{prop:tape1word} to $w_0$
and hence see that $|\widetilde{w_0}|_{\widehat{\Cay}} \geq |w_0|/2 + 1$. 

We divide this instance of stage 2 into phases; each phase except for the
first starts with \tape{2} empty, and ends as soon as \tape{2} is empty again. 
In the proof, we regard an instance of \stage 2 and its first phase as starting
at the beginning of that call to {\bf LookForReduction()} in which \stage
changes from $1$ to $2$.
Each subsequent phase begins at step (A) in the code for Stage 2.
Let $r_i$ be the number of letters that are read from \tape{0} onto
\queue{1} during the $i$-th phase.
Assuming that the algorithm halts at some point at the beginning of or during
phase $i$ (depending on whether we break from the while loop at the end of the
code for case (A), or when there is no letter left to read on \tape{0} and the
condition at the top of the loop fails), the total length of the suffix $w'_0$
of $w$ that remains unprocessed at the beginning of this instance of 
stage 2 is
$1 + r_1 + r_2 + \cdots r_i$ (the $1$ in that sum corresponds to the input letter whose reading provoked the backtrack that put the algorithm into stage 2).
We define $\rho_i\coloneqq r_1+\cdots +r_i$.
To complete the proof it is sufficient to prove that
\[ 1 + \rho_i < |w_0|/2 + 1,\]
since from this it follows (by our application of
Proposition~\ref{prop:tape1word}) that $|w'_0|<|w_0|_{\widehat{\Gamma}}$,
and hence $w'_0 \neq_G w_0^{-1}$ and $w=w_0w'_0 \neq_G 1$.

For $i \ge 1$,
let $s_i$ be the number of reductions (as described in cases (a),
(b) and (c) of the code) made in phase $i$ of stage 2.
We shall need the following lemma.

\begin{lemma}
	\label{lem:numreds}
$s_1+s_2+\cdots + s_i \leq 4(|w_0|+1+\rho_{i-1})$
\end{lemma}
\begin{proof}
The sequence of $s_1+\cdots + s_i$ reductions is applied to a word $w_1$ that is
the concatenation of $w_0$, the letter that sparks the first reduction in
stage 2, and the sequence of letters that are read from \tape{0} to a queue 
in phases 1 to $(i-1)$. 
So $|w_1| = |w_0|+1+r_1 + \cdots + r_{i-1} = |w_0|+1+\rho_{i-1}$.
Reductions are applied to the word $w_1$ during stage 2, and we denote by $w'$
the current replacement of $w_1$ after applying some of these reductions.

If a reduction of type (b) or (c) is applied to $w'$
(that is, a suffix $h_1h_2$ of the word currently on \tape{1} is replaced by the
letter $h_H^c$, or a suffix $\Long{H}h$ is replaced by $\Long{H}$ or $h'$),
then this reduction reduces $|w'|$ and does not increase $|\widehat{w'}|$.
A reduction of type (a) applied to $w'$ is an
application of a rule of one of the types 1--5.
Rules of types 1 and 2 decrease $|w'|$ and do not increase $|\widehat{w'}|$.
Rules of type 3 do not change $|w'|$ and do not increase
$|\widehat{w'}|$, but they could leave both lengths unchanged.
(That could happen if the last letter in the left-hand side $v$ of the
reduction $(v,u)$ being applied to $w'$ was in the same parabolic subgroup as
the letter following the subword $v$ of $w'$.)
Rules of type 4 do not change $|w'|$ but decrease $|\widehat{w'}|$, and
rules of type 5 increase $|w'|$ by $1$ and decrease $|\widehat{w'}|$ by $1$.
So reductions of type (b) or (c) and rules of types 1, 2 or 4 decrease
$|w'|+|\widehat{w'}|$,  whereas rules of type 3 or 5 do not
increase $|w'|+|\widehat{w'}|$ but could leave it unchanged.
However, a rule of type 3 or 5 must be followed immediately by a reduction
of type (b) or (c), which reduces $|w'|$ and does not increase $|\widehat{w'}|$.

It follows that each consecutive pair of reductions in the sequence of
reductions applied to the original word $w_1$ reduces
$|w'| + | \widehat{w'}|$.
Hence the total number of reductions $s_1 + \cdots + s_i$ in the sequence
cannot exceed $2(|w_1| + |\widehat{w_1}|)$. Since $|\widehat{w_1}| \leq |w_1|$,
this number is at most $4|w_1|$, and the result follows.
\end{proof}

By its definition, the constant $C'$ is the maximum number of no-input moves
that are needed by the algorithm during stage 2, first to put a single letter
onto \tape{1} and then to look for (and perform as necessary) a single
reduction of type (a), (b) or (c);
that is from the point marked $\boldsymbol{(**)}$ in the pseudocode to the end
of this iteration of the main while loop of stage 2.
During phase $i$, when $i>1$ 
we need $r_{i-1}$ moves to transfer $r_{i-1}$ letters from the queue to
\tape{2}, at most $r_{i-1}C'$ further moves to transfer those $r_{i-1}$
letters to \tape{1}, and to perform a reduction on each such letter if one
is needed.  Then  for each of these $s_i$ reductions,  up to $k$ new letters
are written onto \tape{2}, and subsequently transferred to \tape{1} and
processed, with each of those $s_ik$ letters needing $C'$ moves for that
process, hence necessitating $s_ikC'$ further moves.  In total this gives 
at most $r_{i-1} + r_{i-1}C' + s_ikC'$ no-input moves during this $i$-th phase.
The same calculation is valid for phase 1 if we define $r_0=1$.
But during phase $i$, $r_i$ letters are read from the input \tape{0} onto the
queue, each one read after at least $K/2$ (and no more than $K/2 + C'$)
no-input moves, and so for $i\geq 1$  we have
\[ \frac{K}{2}r_i \leq (r_{i-1} + r_{i-1}C' + s_ikC')= (r_{i-1}(1+C') + s_ikC') \] 
Then summing (using $r_0=1$) gives
\begin{eqnarray*}
\frac{K}{2}\rho_i &\leq&   (1+\rho_{i-1})(1+C')+(s_1+\cdots + s_i)kC'\\
	&\leq&
  \rho_{i-1}(1+C'+ 4kC') + (1+C' +4kC') +4kC'|w_0|,
\end{eqnarray*}
by Lemma~\ref{lem:numreds}, where $\rho_0 \coloneqq 0$.

Defining $C\coloneqq 1+C'+4kC'$ we derive the recurrence inequality
\[ \frac{K}{2}\rho_i \leq  C\rho_{i-1} + C + 4kC'|w_0| \]
for $i \geq 1$.  By a straightforward induction on $i$ and assuming that
$K > 2C$, we deduce that
\begin{eqnarray*}
\frac{K}{2}\rho_i &\leq& \left(4kC'|w_0|+C\right)\left(1+\frac{2C}{K}+\cdots +
\left(\frac{2C}{K}\right)^{i-1}\right)
< \frac{(4kC'|w_0|+C)K}{K-2C}, \\
\rho_i &<& \frac{2(4kC'|w_0|+C)}{K-2C} \\
\end{eqnarray*}
So, for sufficiently large $K$ ($K > 16kC'+4C$ suffices), we have
$\rho_i<|w_0|/2$, and hence $1+r_1+\cdots r_i < 1 + |w_0|/2$, as required.

This proof of the theorem is completed by the proofs of the two results in the
section that follows.

\section{Two propositions that complete the proof}
\label{sec:relhypprops}

Proposition~\ref{prop:klocalgeodesic} is an attempt to
make the material in the section about
coset subword reduction in \cite[Section 3.4]{Farb} more precise, and to
extend it to relatively hyperbolic groups with $|\cH|>1$. Its precise
formulation is required in the proof of Theorem~\ref{thm:main},
where it is applied within the proof of Proposition~\ref{prop:tape1word},
which was itself used in the proof of Theorem~\ref{thm:main} in the previous
section. Recall from the end of Section~\ref{sec:relhyp} that we defined
$k := 4\delta$, where $\delta$ is a positive integer such that the Cayley
graph $\widehat{\Gamma}$ is $\delta$-hyperbolic.

\begin{proposition}
\label{prop:klocalgeodesic}
Let $w_0$ be a word over $\widehat{A}$ with the following properties.
\begin{enumerate}
\item[(i)] $w_0$ has no subword of the form $h_1h_2$ where
$h_1,h_2 \in \widehat{A}_H$, for some parabolic subgroup $H$ of $G$.

\item[(ii)] For any subword $v$ of $w_0$ with all letters in $\widehat{A}_c$
and $|v|\leq k$, there is no word $u$ over $\widehat{A}_c$
for which $u =_G v$, and $|u| < |v|$.

\item[(iii)] For any subword $v = h_1 v'$ of $w_0$ with $|v| \le k$,
$h_1 \in\widehat{A}_{H}$ for some $H \in \cH$,
and $v'$ over $\widehat{A}_c$, there is no word $u'$ over $\widehat{A}_c$ for
which $u' =_G v'$, $|u'| = |v'|$, and $u'$ starts with a letter from
$\widehat{A}_H$. 

\item[(iv)] For any subword $v = v' h'_1$ of $w_0$ with $|v| \le k$,
$h'_1 \in \widehat{A}_{H'}$ for some $H' \in \cH$, and  $v'$ over
$\widehat{A}_c$, there is no word $u'$ over $\widehat{A}_c$ for
which $u' =_G v'$, $|u'| = |v'|$, and $u'$ ends with a letter from
$\widehat{A}_{H'}$.

\item[(v)] For any subword $v = h_1 v' h'_1$ of $w_0$ with $|v| \le k$, 
$h_1\in\widehat{A}_H$, $h'_1 \in\widehat{A}_{H'}$ for some
$H,H' \in \cH$, and $v'$ over $\widehat{A}_c$, there is no word $u'$ over
$\widehat{A}_c$ for which $u' =_G v'$, $|u'| = |v'|+1$,
and $u'$ starts with a letter from $\widehat{A}_H$ and ends with a
letter from $\widehat{A}_{H'}$.
\end{enumerate}
Then $w_0$ is a $k$-local geodesic in $\cCay$.
\end{proposition}
\begin{proof} 
Suppose that $w_0$ satisfying (i)--(v) is not a $k$-local geodesic.
In that case, $w_0$ must have a non-geodesic subword $v$ with
$\ell \coloneqq |v| \le k$, such that all proper subwords of $v$ are geodesic.
We prove our result by proving that no such $v$ can exist.

We show first that $v$ does not backtrack. If it did then it would visit the
same coset $gH$ twice for some $g \in G$ and  $H \in \cH$, and
then $v$ would have a prefix $v_p h v' h'$, where $v_p$ represents an element
of $gH$, $h,h' \in \widehat{A}_H$, and $v'$ represents an element of $H$.
Furthermore, assumption (i) implies that the first and last letters
of $v'$ do not lie in $H$, so $v'$ must have length greater than one. But then,
since $v'$ is equal in $G$ to an element of length $1$ over $\widehat{A}_H$,
it cannot be geodesic in $\cCay$, contradicting the choice of $v$.

We show next that $v$ is a $(3,0)$-quasigeodesic in $\cCay$.
Since proper subwords of $v$ are geodesic, a geodesic representative
of $v$ has length at least $\ell - 2$, so the claim holds if $\ell \ge 3$.
Since all elements of $\widehat{A}$ represent nontrivial elements of $G$,
we cannot have $\ell=1$. The claim holds if $\ell=2$ and $v$ has
$\cCay$-length $1$, and the only other case to consider is $\ell=2$ and
$v =_G 1$. 
If both letters of $v$ were in $A \subseteq \widehat{A}_c$, then assumption (ii) (applied to $v$) would be contradicted with $u=\emptyword$. So at least one of the two 
letters is in a parabolic subgroup, as is the other (its inverse), and 
assumption (i) is contradicted.
It follows that $v$ is a $(3,0)$-quasigeodesic, as claimed.

Now let $u$ be a word over $\widehat{A}$ with $u=_G v$ such that $u$ is geodesic
in $\cCay$, and hence $|u| < |v|$. Then $u$ is without backtracking by
essentially the same argument that we applied to $v$.
Now, by assumption (i) of the proposition, the components of $v$ are single
letters, and the same applies to $u$, since it is geodesic in $\cCay$.
Observe that, by assumption (ii) of the proposition, at least one of the
words $v$ and $u$ must
have a component of $\Cay$-length greater than $c$ and then, by BCPP and the
choice of $c = c(3)$, this component has a connected component in the other
one of the two words. Let $h_1,h_2 \in \widehat{A}$ be connected components of $v$ and
$u$, respectively.  We claim also that, if either of these components is at the
beginning or end of $v$ or $u$, then so is its connected component.
To see this, suppose for example that $h_2$ is at the beginning of $u$,
so $u = h_2u'$ and let $v = v_p h_1 v'$. Then, since $h_1$ and $h_2$ are
connected components, the prefix $v_p$ represents an element of $H$. So,
if $v_p$ is non-empty, then it is a proper subword of $v$ and hence geodesic,
so it has length $1$ and $v_p \in \widehat{A}_H$. But then the prefix $v_p h_1$
of $v$ contradicts assumption (i). So $v_p$ must be empty, as claimed.

So we can write
$v = v_p h_1 v_s$ and $u = u_p h_2 u_s$, where $h_1,h_2 \in \widehat{A}_H$ are the
connected components, $v_p$ is empty if and only if $u_p$ is empty, and $v_s$
is empty if and only if $u_s$ is empty.  Since $|u| < |v|$, we have
$|u_p|+|u_s| < |v_p|+|v_s|$. So either $|u_p| < |v_p|$ or $|u_s|<|v_s|$. 

If the words $v_p$ and $v_s$ are both non-empty, then 
$v_ph_1H=u_ph_2H$ and hence
$(v_p h_1)^{-1} (u_p h_2) \in H$, while $v_ph_1v_s=_G u_ph_2u_s$ and hence
$(h_1 v_s) (h_2 u_s)^{-1} =_G v_p^{-1}u_p \in H$.
Now if $|u_p|<|v_p|$, there is an element $h \in \widehat{A}_H$ with $u_ph=_G v_ph_1$
and $|u_ph|<|v_ph_1|$, and so $v_ph_1$ is non-geodesic, while if $|u_s|<|v_s|$,
there is an element $h \in \widehat{A}_H$ with $h_1v_s=_G hu_s$ and $|hu_s|<|h_1v_s|$,
and so $h_1 v_s$ is non-geodesic, contradicting our choice of $v$. So at least
one of $v_p$ and $v_s$ must be empty. 

More generally, the same argument shows 
that any component of
$v$ or of $u$ of $\Cay$-length greater than $c$ must be at the beginning or the
end of the word.
To finish we consider separately the two cases (a) that $v_p$ (and hence $u_p$)
is empty and (b) that $v_s$ (and hence $u_s$) is empty.

We consider first case (a) 
that $v_p$ and $u_p$ are empty, and hence that $|u_s| < |v_s|$.
Then we have $v_s =_G h u_s$ for some $h \in \widehat{A}_H$ and, since the proper subword
$v_s$ of $v$ is a $\cCay$-geodesic, so is $h u_s$, and we have
$|v_s| =|hu_s|$ and $|u_s| = |v_s|-1$.
If $h$ had $\Cay$-length greater than $c$, then by BCPP it would have a
connected component in $v_s$ which, by the same argument as we used above,
would be at the beginning of $v_s$. But then the first two letters of
$v = h_1 v_s$ would violate assumption (i) of the proposition. So $h$ has
$\Cay$-length at most $c$, that is, $h \in \widehat{A}_c$. 
Hence, if neither $v$ nor $u$ ends with a component of $\Cay$-length greater
than $c$, then all components of $v_s$ and of $h u_s$ have $\Cay$-length
at most $c$ (that is, $v_s$ and $hu_s$ are words over $\widehat{A}_c$).
In that case, since $|h u_s| = |v_s|$, the subword $v$ of $w_0$ violates
assumption (iii) with $v'=v_s$ and $u'=hu_s$. 
So, to finish consideration of case (a), we need to deal with the situation
where at least one of $v$ or $u$ ends with a component of $\Cay$-length greater
than $c$.

Now, by the same arguments that we applied earlier,
if $v$ ends with a component $h'_1 \in \widehat{A}$ of $\Cay$-length greater
than $c$ in a parabolic subgroup $H'$, then $u$ must also end with a component
$h'_2$ in $\widehat{A}_{H'}$, and if $u$ ends with a component $h'_2 \in \widehat{A}$ of $\Cay$-length
greater than $c$, then it has a connected component $h'_1$ at the end of $v$.
In either case, we can write $v_s = v_{\sp} h'_1$ and $u_s = u_{\sp} h'_2$
for prefixes $v_{\sp}$ and $u_{\sp}$ of $v_s$ and $u_s$, and then
$v_{\sp} =_G h u_{\sp} h'$ for some $h' \in \widehat{A}_{H'}$,
where $|h u_{\sp} h'| = |u_{\sp}|+2 = |u_s|+1 = |v_s| = |v_{\sp}|+1$.
Now, since $v_{\sp}$ is a geodesic representative of $h u_{\sp} h'$ with
$|v_{\sp}| = |h u_{\sp} h'|-1$, we see that the word $h u_{\sp} h'$ is a
$(3,0)$-quasigeodesic word in $\cCay$. Then we can show using BCPP as in the
previous paragraph that both $h$ and $h'$ have $\Cay$-length at most $c$
(that is, are in $\widehat{A}_c$),
so the word $v = h_1 v_{\sp} h'_1$ violates assumption (v).

The proof in case (b), when $u_s$ and $v_s$ are empty, is similar:
in this case one of the assumptions (iv) and (v) is violated.
\end{proof}

\begin{proposition} \label{prop:tape1word}
Suppose that the algorithm described in Section~\ref{sec:theTM} is applied
to an input word $w$, and let $w_0$ be the word over
$\widehat{A}_c \cup \bigcup_{H \in \cH} \{\Long{H}\} $ stored on \tape{1} at
some point during the execution of the algorithm immediately before input is
sought from either \tape{0} or \tape{2} (as appropriate). Then, provided that
$|w_0|>1$, we have $|\widetilde{w_0}|_{\widehat{\Cay}} \geq |w_0|/2 + 1$,
for all words $\widetilde{w_0}$ over $\widehat{A}$
obtained from $w_0$ by replacing each appearance of a symbol $\Long{H}$ by 
some element of $H$ of length greater than $c$ (if a specific symbol
$\Long{H}$ appears more than once, we need not use the same element of $H$ to
replace it on each occasion). 
\end{proposition}
\begin{proof}
We first check that the five hypotheses of Proposition~\ref{prop:klocalgeodesic}
are satisfied by the word $\widetilde{w_0}$. 
For hypothesis (i), note first
that the reduction rules of type 1 together with the actions in case (b) of the
algorithm ensure that \tape{1} has no subwords $h_1h_2$ with
$h_1,h_2 \in \widehat{A}_{c,H}$ for any $H \in \cH$.
Note that we never write a letter $\Long{H}$ to \tape{2},
so we never read this letter from the input tape or \tape{2}, and we never
write it to \tape{1} when the rightmost letter on \tape{1} is in $H$.
Furthermore, if $h \in \widehat{A}_{c,H}$ is written to \tape{1} when the last
letter is $\Long{H}$, then that letter $h$, and possibly also $\Long{H}$ is
immediately removed as described in case (c) of the algorithm.
So, after any such reduction, the word $w_0$ has no subword of the form
$h\Long{H}$, $\Long{H} h$ or $\Long{H} \Long{H}$ with
$h \in \widehat{A}_{c,H}$. So hypothesis (i) is satisfied.

The reduction rules of types 2 and 3 ensure that hypotheses (ii) and (iii)
of Proposition~\ref{prop:klocalgeodesic} are satisfied by $\widetilde{w_0}$.

Suppose that hypothesis (iv) is not satisfied by $\widetilde{w_0}$, and so
it has a  subword $v = v' h'_1$, and there  is a word
$u'$ over $\widehat{A}_c$ with the specified properties.
Let $h'_2 \in H'$ be the last letter of $u'$.
Then $h'_2$ has $\Cay$-length at most $c$ by the assumption of hypothesis (iv).
If $h'_1$ has $\Cay$-length at most $c$, then it is represented on \tape{1}
by a letter in $\widehat{A}_{c,H'}$, and a reduction rule of type 4 would have
been applied to replace $v = v' h'_1$ by $u = u' h'_1$. On the other hand,
if $h'_1$ has $\Cay$-length greater than $c$, then it is represented on
\tape{1} by the letter $\Long{H'}$ and, at some earlier stage, immediately
before the letter $\Long{H'}$ was written to \tape{1},  \tape{1} would have had
a suffix $v' h'$ with $h'$ a letter in $\widehat{A}_{c,H'}$. But then a
reduction rule of type 4 would again have been applicable. 
So we have a contradiction in both cases.

Using a similar argument, if hypothesis (v) is not satisfied by
$\widetilde{w_0}$, then a reduction rule of type 5 would have been applicable
at some stage. So all hypotheses of Proposition~\ref{prop:klocalgeodesic}
are satisfied by $\widetilde{w_0}$, as claimed.

So, by Proposition~\ref{prop:klocalgeodesic}, the word $\widetilde{w_0}$ is a
$k$-local geodesic in $\cCay$ and then by \cite[Proposition 2.1]{Holt},
provided that $|w_0|>1$ (note that, since $\widetilde{w_0}$ has no pair of
successive letters in the same parabolic subgroup,
it is equal to its derived word),
the group element defined by $\widetilde{w_0}$ is at $\cCay$-distance at least
$|w_0|/2+1$ from the origin.
\end{proof}

\bibliographystyle{abbrv}
\bibliography{relhypRT}
\end{document}